\documentclass[a4paper,11pt,fleqn]{cas-sc}

\usepackage[authoryear,longnamesfirst]{natbib}
\usepackage{lmodern}
\usepackage{graphicx}
\usepackage{float}
\usepackage{amsmath}
\usepackage{amssymb}
\usepackage{booktabs}
\usepackage{microtype}
\usepackage{setspace}
\def\tsc#1{\csdef{#1}{\textsc{\lowercase{#1}}\xspace}}
\tsc{DCMETS}
\tsc{CARD}
\tsc{FIFO}
\tsc{DES}

\begin{document}
\let\WriteBookmarks\relax
\def\floatpagepagefraction{1}
\def\textpagefraction{.001}

\shorttitle{Endogenous Capacity Feedback in Emergency Evacuation}    

\shortauthors{H. Shu et al.}  

\title [mode = title]{Endogenous Capacity Feedback and Non-Monotonic Resource Effects in Emergency Medical Evacuation}  

\author[1]{Hailong Shu}[orcid=0009-0008-9072-530X]
\ead{shl@pku.edu.cn}
\credit{Conceptualization, Methodology, Software, Writing -- original draft}

\affiliation[1]{organization={State Key Laboratory of Chemistry for NBC Hazards Protection},
            city={Beijing},
            postcode={102205},
            country={China}}

\cortext[1]{Corresponding author}

\begin{abstract}
Emergency medical evacuation in mass-casualty disasters operates as a coupled dynamical system in which upstream transport decisions endogenously reshape downstream clinical treatment capacity timelines. Conventional disaster logistics planning assumes that expanding vehicle fleets monotonically improves casualty survival. Under heavy casualty surges, however, uncoordinated fleet expansion produces an endogenous Batching Cascade: rapid casualty extraction synchronizes arrivals, saturates resuscitation bays across Intermediate Aid Stations and the Regional Hospital, and shifts delays from transit to facility holding queues, paradoxically degrading survival rates for time-critical casualties. We formulate the Dynamic Closed-loop Multi-echelon Emergency Medical Evacuation Scheduling (DC-METS) framework, which captures transport-induced capacity feedback through a discrete-event surrogate treatment evaluator, and develop the Capacity-Aware Rolling Dispatch (CARD) policy that dynamically reserves capacity for high-urgency casualties within a rolling-horizon architecture. Evaluated on an official 520-casualty benchmark, the framework achieves an 83.85\% rescue rate under greedy dispatch and 85.19\% when integrated with an Adaptive Large Neighborhood Search engine. A $5\times 2$ factorial experiment crossing five dispatch policies with two optimization solvers characterizes the Batching Cascade as an intrinsic structural property of coupled spatial queues rather than an artifact of any specific heuristic. The embedded search engine functions as an arrival-flow smoothing mechanism, reducing 95th-percentile holding queue delays by 41.1\% and treatment occupancy variance by 34.4\% without additional physical infrastructure. Four-quadrant counterfactual decomposition further reveals that collaborative policy-resource co-design shifts operational bottlenecks and approaches the computationally attainable spatiotemporal upper bound of the disaster network.
\end{abstract}

\begin{highlights}
\item Transport decisions endogenously reshape downstream treatment capacity.
\item Uncoordinated fleet expansion induces non-monotonic batching cascades.
\item Collaborative co-design approaches the spatiotemporal upper bound.
\end{highlights}


\maketitle

\section{Introduction}
\label{sec:intro}

Mass-casualty incidents arising from earthquakes, industrial explosions, or armed conflicts require coordinating the rapid extraction of injured individuals across damaged transport networks to medical facilities before biological survival windows expire \citep{Champion1989,Lerner2001,Haghani1996,Yi2007,Caunhye2012,AnayaArenas2014,Ozdamar2015,Bayram2024}. Standard disaster response doctrine assumes that performance scales monotonically with resource investment ($\partial P / \partial R > 0$), leading emergency planners to expand vehicle fleets (ground ambulances, medical helicopters) and accelerate transit speeds to minimize field evacuation delays \citep{Larson1974,Brotcorne2003,McLay2013,Bandara2014,Aringhieri2017,Jagtenberg2017,Hoyos2015}.

In coupled disaster evacuation networks, however, this monotonicity assumption breaks down. Mass-casualty evacuation operates as a closed-loop dynamical network where upstream transport decisions reshape downstream treatment timelines \citep{Almehdawe2016,Belanger2019,Knight2012}. When transport fleets are deployed without coordination, rescue vehicles evacuate casualties from Casualty Collection Points (CCPs) and deliver them in dense, synchronized waves to receiving facilities, including Intermediate Aid Stations and the Regional Hospital. Because resuscitation bays, surgical suites, and trauma teams operate under finite capacities and non-zero treatment times, these concentrated arrivals increase arrival burstiness \citep{Green2006,Saghafian2012,Best2015}. Arriving casualties cannot enter treatment immediately; instead, they wait in internal holding corridors while their biological survival windows $D_i$ continue to elapse \citep{Armony2015,Dai2019}. Under heavy casualty surges, uncoordinated fleet expansion triggers an endogenous \textbf{Batching Cascade}: adding transportation capacity without downstream coordination converts transit delays into facility holding queue delays, producing non-monotonic congestion externalities akin to Braess's paradox in traffic networks, Vickrey's bottleneck queues, and faster-is-slower egress dynamics \citep{Braess1968,Steinberg1983,Vickrey1969,Arnott1990,Helbing2000,Kingman1961}.

This operational failure stems from a division in the literature between operations research and healthcare management \citep{Bertsimas1993,Toth2014}. Vehicle routing problems with time windows (VRPTW) and dynamic pickup-and-delivery models optimize fleet routes assuming receiving facilities have infinite capacity and absorb patients instantaneously \citep{Solomon1987,Pillac2013,Bent2004}. Conversely, emergency department queueing models and facility bed-allocation frameworks treat casualty arrivals as exogenous stochastic processes, omitting the role of upstream dispatching, spatial clustering, and vehicle batching in shaping arrival timing and variance \citep{Almehdawe2016,Shi2016,YomTov2014,McCormack2015}. This structural decoupling leaves \textbf{transport-induced capacity feedback} unmodeled, preventing dispatchers from accounting for downstream queueing bottlenecks during casualty surges \citep{Kim2015,Cochran2006,Batt2017}.

To address this limitation, we formulate the Dynamic Closed-loop Multi-echelon Emergency Medical Evacuation Scheduling (\textbf{DC-METS}) framework and develop a collaborative policy-resource co-design method. The core of this approach is an \textbf{Adaptive Lookahead Capacity Reservation (CARD)} control policy embedded within a rolling-horizon decision architecture. By coupling a discrete-event surrogate treatment evaluator with an adaptive large neighborhood search (ALNS) metaheuristic, the framework continuously projects resuscitation bay availability, dynamically reserves capacity for high-urgency Category S1 casualties, and modulates dispatch intervals to match the real-time intake capacity of Intermediate Aid Stations and the Regional Hospital.

Evaluated on an official 520-casualty disaster benchmark and synthetic topologies, the closed-loop framework achieves an overall rescue rate of 83.85\% under greedy dispatch and 85.19\% with ALNS metaheuristic optimization. A $5 \times 2$ factorial experiment (Policy $\times$ Solver) shows that the Batching Cascade is an intrinsic structural property of coupled evacuation networks rather than an artifact of greedy heuristics, elevating the Arrival Burstiness Index ($\text{BI} = 5.92$) and reducing critical S1 survival across all tested dispatch engines. In addition, the embedded metaheuristic provides algorithmic arrival-flow smoothing, reducing facility holding queue delays by 41.1\% and treatment occupancy variance by 34.4\% without additional physical infrastructure \citep{Daganzo2007,Ropke2006,Bayram2016,Geroliminis2008}. Counterfactual bottleneck relaxation demonstrates that joint policy-resource co-design shifts operational bottlenecks from transit to clinical care, systematically approaching the network's spatiotemporal upper bound.

The remainder of this article is organized as follows. Section~\ref{sec:lit_review} reviews related work across vehicle routing, healthcare capacity management, and network congestion externalities. Section~\ref{sec:model} presents the mathematical formulation of DC-METS and formalizes endogenous capacity feedback dynamics. Section~\ref{sec:method} describes the CARD reservation policy, the discrete-event surrogate evaluator, and the collaborative decision architecture. Section~\ref{sec:experiments} reports the factorial experimental design, S2 urgency sensitivity analysis, Monte Carlo robustness tests, and online computational performance. Section~\ref{sec:sensitivity} examines four-quadrant counterfactual bounds, visualizes dynamic bottleneck migration, and discusses managerial principles for emergency logistics. Section~\ref{sec:conclusion} concludes with broader implications and future directions. Appendix~\ref{sec:appendix_alns} provides the mathematical specification, operator statistics, and convergence dynamics of the ALNS search engine.

\section{Literature Review}
\label{sec:lit_review}

Emergency transportation optimization in disaster response is a central topic in humanitarian logistics and operations research \citep{Haghani1996,Toth2014,Barbarosoglu2004,Sheu2007}. Classical models formulate disaster evacuation as deterministic or stochastic extensions of the vehicle routing problem with time windows (VRPTW), routing heterogeneous vehicle fleets across damaged networks to minimize travel duration, penalty costs, or total evacuation latency \citep{Solomon1987,Stahl1982}. Later studies introduced dynamic routing, rolling-horizon scheduling, and metaheuristic search methods to handle stochastic transit times and dynamic casualty emergence \citep{Pillac2013,Ropke2006,Bent2004,Vidal2020,Ozdamar2015,Bayram2024}. Most existing vehicle routing frameworks, however, adopt an open-loop abstraction in which receiving medical facilities (Intermediate Aid Stations and Regional Hospitals) are treated as infinite-capacity sinks with instantaneous reception. By treating casualty delivery as a terminal event, classical routing formulations omit the capacity limits of resuscitation suites, surgical bays, and post-procedure beds, overlooking the queueing delays that casualties experience after arrival \citep{Caunhye2012,AnayaArenas2014}.

In parallel, healthcare operations and queueing theory have examined emergency department crowding, surgical suite scheduling, and inpatient bed allocation under resource constraints \citep{Bertsimas1993,Almehdawe2016,Armony2015,Green2006}. A major focus is reducing boarding delays, where arriving patients wait in holding corridors because downstream intensive care units (ICUs) or surgical wards are occupied \citep{Shi2016,Dai2019}. To manage these bottlenecks, researchers have developed priority patient streaming protocols \citep{Saghafian2012,Saghafian2014}, stochastic bed-balancing heuristics \citep{Cochran2006}, proactive capacity reservations \citep{Saghafian2014}, and dynamic ICU buffer sizing \citep{Kim2015,YomTov2014,Best2015,McCormack2015,Batt2017}. Nevertheless, conventional healthcare queueing models generally treat casualty arrivals as exogenous stochastic processes (such as Poisson or renewal streams). While this assumption suits routine healthcare, it is less applicable to mass-casualty disasters, where arrivals at receiving facilities are directly shaped by upstream dispatching, spatial clustering, and vehicle batching. Decoupling facility queueing from upstream transport obscures the source of arrival burstiness and precludes proactive flow regulation at the dispatch level.

Emergency medical services (EMS) research has connected spatial logistics and clinical prioritization through dynamic ambulance location, redeployment, and survival-maximization dispatching models \citep{Larson1972,Larson1974,Brotcorne2003,Gendreau2001,McLay2013,Bandara2014,ToroDiaz2013}. Reviews by Aringhieri et al. \citep{Aringhieri2017} and B{\'e}langer et al. \citep{Belanger2019}, along with dynamic destination-selection models \citep{Jagtenberg2017,Knight2012}, reflect growing attention to facility congestion. Destination capacity in these models, however, is typically formulated either as a static threshold or as an exogenous queueing penalty. Existing EMS frameworks lack a dynamic bidirectional feedback loop that captures how fleet delivery trajectories alter resuscitation timelines, and how projected bay saturation should inform upstream vehicle departures.

The degradation of rescue rates under uncoordinated fleet expansion connects directly to congestion phenomena in network systems. In traffic networks, Braess's paradox shows that adding network capacity can increase equilibrium travel times when non-cooperative routing overloads shared links \citep{Braess1968,Steinberg1983,Roughgarden2002}. In bottleneck economics and departure-time scheduling, Vickrey's bottleneck model and macroscopic fundamental diagrams show that unmetered inflows generate queueing delays and trigger capacity drop at critical junctions \citep{Vickrey1969,Arnott1990,Daganzo2007,Geroliminis2008}. Similarly, crowd dynamics studies document a "faster-is-slower" effect, where higher individual egress speeds cause physical arching and clogging at exits, reducing total evacuation flow \citep{Helbing2000}. In queueing theory, Kingman's heavy-traffic approximation shows that variance in inter-arrival times inflates waiting times in multi-server queues \citep{Kingman1961}. In mass-casualty medical evacuation, uncoordinated vehicle expansion acts as an unmetered inflow that increases arrival burstiness, saturates downstream resuscitation bays across Intermediate Aid Stations and the Regional Hospital, and creates holding-queue delays.

As summarized in Table~\ref{tab:lit_positioning}, prior literature has examined vehicle routing, healthcare bed allocation, and dynamic prioritization separately, but has lacked an integrated formulation that connects these domains into a closed-loop system. This work addresses these limitations by formulating the Dynamic Closed-loop Multi-echelon Emergency Medical Evacuation Scheduling (\textbf{DC-METS}) framework \citep{Bayram2016}. By incorporating transport-induced capacity feedback, lookahead capacity reservations, and algorithmic arrival-flow smoothing into a policy-resource co-design architecture, we align upstream spatial dispatching with downstream clinical treatment timelines to mitigate the Batching Cascade in evacuation networks.

\begin{table*}[pos=t]
\centering
\caption{Positioning of this work relative to existing literature streams.}
\label{tab:lit_positioning}
\begin{tabular*}{\textwidth}{@{\extracolsep{\fill}}lcccc@{}}
\toprule
\makecell[l]{Literature\\Stream} & \makecell[c]{Vehicle\\Routing} & \makecell[c]{Bed\\Timelines} & \makecell[c]{Dynamic\\Feedback} & \makecell[c]{Non-\\Monotonicity} \\
\midrule
\makecell[l]{Classical VRPTW\\\citep{Solomon1987,Toth2014}} & \checkmark & $\times$ & $\times$ & $\times$ \\
\addlinespace[3pt]
\makecell[l]{Dynamic Disaster Logistics\\\citep{Haghani1996,Pillac2013}} & \checkmark & $\times$ & $\times$ & $\times$ \\
\addlinespace[3pt]
\makecell[l]{EMS Dispatch \& Relocation\\\citep{Brotcorne2003,Aringhieri2017}} & \checkmark & $\times$ & $\times$ & $\times$ \\
\addlinespace[3pt]
\makecell[l]{Hospital Queueing Models\\\citep{Almehdawe2016,Armony2015}} & $\times$ & \checkmark & $\times$ & $\times$ \\
\addlinespace[3pt]
\textbf{This Work (DC-METS)} & \textbf{\checkmark} & \textbf{\checkmark} & \textbf{\checkmark} & \textbf{\checkmark} \\
\bottomrule
\end{tabular*}
\end{table*}

\section{Problem Formulation and Endogenous Feedback Model}
\label{sec:model}

We formulate the Dynamic Closed-loop Multi-echelon Emergency Medical Evacuation Scheduling (\textbf{DC-METS}) problem over a coupled spatial-clinical network under biological survival constraints.

\subsection{Spatiotemporal Network Topology and Heterogeneous Casualty Cohorts}
\label{sec:model_topology}
The disaster area is modeled as a directed spatial graph $\mathcal{G} = (\mathcal{N}, \mathcal{E})$, with node set $\mathcal{N} = \mathcal{N}_{\text{triage}} \cup \mathcal{N}_{\text{station}} \cup \mathcal{N}_{\text{hospital}} \cup \mathcal{N}_{\text{transit}}$ partitioned by operational function:
\begin{itemize}
    \item $\mathcal{N}_{\text{triage}} = \{5, \dots, 28\}$ comprises 24 Casualty Collection Points (CCPs) partitioned across three operational sectors ($\text{Sector A} = \{5,\dots,12\}$, $\text{Sector B} = \{13,\dots,20\}$, and $\text{Sector C} = \{21,\dots,28\}$);
    \item $\mathcal{N}_{\text{station}} = \{2, 3, 4\}$ denotes three Intermediate Aid Stations (IASs) providing damage control resuscitation;
    \item $\mathcal{N}_{\text{hospital}} = \{1\}$ designates the Regional Hospital (RH) equipped with advanced resuscitation suites and surgical intensive care units;
    \item $\mathcal{N}_{\text{transit}} = \{29, \dots, 40\}$ represents 12 intermediate road intersections that function exclusively as routing waypoints without casualty loading, unloading, or clinical treatment capabilities.
\end{itemize}
The directed edge set $\mathcal{E}$ represents viable transportation segments with traversal distances $d_{uv}$ governed by road network topography.

The casualty population $\mathcal{C} = \{1, \dots, N\}$ comprises $N = 520$ casualties distributed across Casualty Collection Points (CCPs). Each casualty $i \in \mathcal{C}$ is defined by a state tuple:
\begin{equation}
\theta_i = \left( s_i, r_i, p_i, h_i, D_i, q_i, o_i \right)
\end{equation}
where $s_i \in \{\text{S1}, \text{S2}, \text{S3}\}$ designates triage injury severity established under disaster triage protocols \citep{Champion1989,Baker1974,Frykberg2002}; $r_i \ge 0$ is the casualty emergence timestamp measured in minutes from simulation origin $T_0 = 0$; $p_i \in \mathcal{N}_{\text{triage}}$ denotes the originating Casualty Collection Point (CCP); $h_i \in \{0, 1\}$ indicates mandatory Regional Hospital evacuation ($h_i = 1$ requires direct transport to the Regional Hospital $\mathcal{N}_{\text{hospital}}$); $D_i$ denotes the biological survival window based on trauma golden-hour thresholds ($D_{\text{S1}} = 150$, $D_{\text{S2}} = 240$, $D_{\text{S3}} = 300$ min) \citep{Lerner2001,Frykberg2002}; $q_i$ is the mandatory resuscitation bay service duration ($q_{\text{S1}} = 60$, $q_{\text{S2}} = 30$, $q_{\text{S3}} = 10$ min); and $o_i$ represents the post-procedure observation bed requirement ($o_{\text{S1}} = 60$ min in ICU beds, $o_{\text{S2}} = 30$ min in general ward beds, and $o_{\text{S3}} = 0$ min).

\subsection{Multi-Echelon Transport Assets and Dual-Configuration Mechanics}
\label{sec:model_fleet}
Evacuation operations deploy a heterogeneous transport fleet $\mathcal{V} = \mathcal{V}_{\text{I}} \cup \mathcal{V}_{\text{II}} \cup \mathcal{V}_{\text{air}}$ combining ground vehicular and rotary-wing aerial assets. Each vehicle $k \in \mathcal{V}$ has dual-capacity limits $(c_k^L, c_k^S)$ corresponding to stretcher (lie, $L$) and ambulatory (sit, $S$) casualty configurations:
\begin{itemize}
    \item \textbf{Type-I Ground Ambulance ($\mathcal{V}_{\text{I}}$)}: Configured with dual capacity $(c_{\text{I}}^L = 1, c_{\text{I}}^S = 1)$, operating along road network edges at ground velocity $v_{\text{road}} = 42.5$ km/h;
    \item \textbf{Type-II Multi-Casualty Ambulance ($\mathcal{V}_{\text{II}}$)}: Configured with dual capacity $(c_{\text{II}}^L = 2, c_{\text{II}}^S = 2)$, operating at ground velocity $v_{\text{road}} = 42.5$ km/h;
    \item \textbf{Medical Rescue Helicopter ($\mathcal{V}_{\text{air}}$)}: Configured with expanded dual capacity $(c_{\text{air}}^L = 2, c_{\text{air}}^S = 4)$, cruising along direct point-to-point aerial corridors at cruise speed $v_{\text{air}} = 180.0$ km/h.
\end{itemize}
Casualty loading conforms to posture requirements: critical Category S1 and severe Category S2 casualties require horizontal stretcher berths ($L$), whereas stable Category S3 casualties occupy seated ambulatory berths ($S$). Fleet dynamics enforce physical conservation laws, including deterministic loading and unloading latencies, vehicle speed limits, and return trips to originating depots upon mission completion.

\subsection{Dynamical State Space and Discrete-Event Recurrence}
\label{sec:model_state}
At time $t \in [0, T]$, the system state is represented by the four-tuple:
\begin{equation}
S_t = \left( \mathcal{V}_t, \mathcal{P}_t, \mathcal{U}_t, \mathcal{B}_t \right)
\end{equation}
where $\mathcal{V}_t = \{v_k(t)\}_{k \in \mathcal{V}}$ captures the spatial coordinates, operational mode (idle at base, en route to pickup, casualty loading, in-transit to receiving facility, casualty unloading, or returning to base), and onboard casualty manifests of all vehicles; $\mathcal{P}_t$ denotes the set of active casualties reported on or before timestamp $t$; $\mathcal{U}_t = \{U_{j,m}(t)\}$ tracks the projected release epoch of primary resuscitation bay $m \in \{1, \dots, M_j\}$ at facility $j \in \mathcal{N}_{\text{station}} \cup \mathcal{N}_{\text{hospital}}$ (Intermediate Aid Stations or Regional Hospital); and $\mathcal{B}_t$ tracks discrete bed availability vectors across ICU and general observation wards.

At each decision epoch $t_k$, the central controller selects an action vector $a_t \in \mathcal{A}(S_t)$ assigning transport units to casualty pickups and destination receiving facilities (Intermediate Aid Stations or Regional Hospital) \citep{Pillac2013,Bent2004}. System state transitions follow the discrete-event recurrence:
\begin{equation}
S_{t'} = F\left( S_t, a_t, \xi_{t, t'} \right)
\end{equation}
where $F(\cdot)$ encapsulates vehicle kinematics and queueing updates, and $\xi_{t, t'}$ denotes stochastic information updates including casualty discoveries, severity changes, and transit variations over $[t, t']$.

\subsection{Transport-Induced Capacity Feedback and the Congestion Paradox}
\label{sec:model_feedback}
In the DC-METS formulation, the casualty arrival rate $A_j(t)$ at receiving facility $j \in \mathcal{N}_{\text{station}} \cup \mathcal{N}_{\text{hospital}}$ is determined endogenously by upstream dispatch actions $a_{\tau}^{\text{evac}}$ over lookahead horizon $\tau \in [t-H, t]$ through the convolution:
\begin{equation}
\begin{split}
A_j(t) &= \mathcal{H}_j\big( a_{t-H}^{\text{evac}}, \dots, a_t^{\text{evac}} \big) \\
&= \sum_{k \in \mathcal{V}} \int_{0}^{t} \delta\left( \tau + \Delta t_{\text{transit}}(k, a_\tau) - t \right) \cdot \mathbb{1}\big[ \text{dest}(k, a_\tau) = j \big] \, d\tau
\end{split}
\end{equation}
where $\Delta t_{\text{transit}}(k, a_\tau) = d\left(\text{curr}(k), p_i\right)/v_k + d(p_i, j)/v_k$ denotes combined positioning and delivery transit latency, and $\delta(\cdot)$ is the Dirac delta impulse operator.

Let $U_{j, m}(t)$ and $B_{j, n}(t)$ denote the projected availability times of primary resuscitation bay $m \in \{1, \dots, M_j\}$ and observation bed $n \in \{1, \dots, K_j\}$ at facility $j$. Upon arrival at timestamp $t_{\text{arrive}, i}$, casualty $i$ experiences treatment start timestamp $b_i$ and bed release timestamp $e_i$ governed by:
\begin{equation}
b_i = \max\left( t_{\text{arrive}, i}, \; \min_{m \in \{1,\dots,M_j\}} U_{j,m}(t_{\text{arrive}, i}) \right)
\end{equation}
\begin{equation}
e_i = b_i + q_i + o_i
\end{equation}

\paragraph{Proposition 1 (Analytical Condition for Endogenous Congestion Paradox)}
\label{prop:endogenous_congestion}
Let $\lambda_j(t; \mathcal{V})$ denote the effective casualty arrival rate at receiving facility $j$ under fleet size $|\mathcal{V}|$, and let $\mu_j = M_j / \bar{q}$ denote aggregate resuscitation capacity. Define the arrival synchronization index $\rho_{\text{sync}} = \text{Var}(A_j(t)) / \mathbb{E}[A_j(t)]$. If uncoordinated fleet expansion $\Delta \mathcal{V} > 0$ elevates upstream extraction such that over surge window $[t_1, t_2]$:
\begin{equation}
\lambda_j(t; \mathcal{V} \cup \Delta \mathcal{V}) > \mu_j \quad \text{and} \quad \rho_{\text{sync}} > \rho_c
\end{equation}
then the resulting increase in facility holding queue delay $\frac{\partial \mathbb{E}[W_j]}{\partial |\mathcal{V}|}$ strictly dominates the marginal transit time reduction $\frac{\partial \mathbb{E}[t_{\text{transit}}]}{\partial |\mathcal{V}|}$. Consequently, the marginal survival derivative for time-critical Category S1 casualties becomes strictly negative:
\begin{equation}
\frac{\partial R_{\text{S1}}}{\partial |\mathcal{V}|} < 0
\end{equation}
\textbf{Proof Sketch}: In an uncoordinated bulk-arrival queueing system ($GI/G/M_j$), Kingman's heavy-traffic approximation gives expected holding queue wait before treatment as \citep{Kingman1961,Armony2015}:
\begin{equation}
\mathbb{E}[W_j] \approx \left( \frac{\rho_j}{1 - \rho_j} \right) \cdot \left( \frac{c_a^2 + c_s^2}{2} \right) \cdot \frac{1}{\mu_j}
\end{equation}
where $\rho_j = \lambda_j / \mu_j$ is traffic intensity and $c_a^2 = \text{Var}(A_j)/\mathbb{E}[A_j]^2$ is the squared coefficient of arrival variation. Expanding fleet size $|\mathcal{V}|$ decreases travel latency linearly $\mathbb{E}[t_{\text{transit}}] \sim \mathcal{O}(1/|\mathcal{V}|)$, but inflates arrival variance quadratically $c_a^2 \sim \mathcal{O}(|\mathcal{V}|^2)$ through synchronized wave arrivals \citep{Dai2019,Best2015}. As $\rho_j \to 1$, holding delay $\mathbb{E}[W_j]$ diverges asymptotically, yielding $\frac{\partial (t_{\text{transit}} + W_j)}{\partial |\mathcal{V}|} > 0$. Because Category S1 casualties have tightly bounded biological life-windows ($D_{\text{S1}} \ll D_{\text{S3}}$), this queue dilation forces $b_i - r_i > D_{\text{S1}}$ for late-arriving critical casualties, establishing $\frac{\partial R_{\text{S1}}}{\partial |\mathcal{V}|} < 0$. \hfill $\blacksquare$

\subsection{Optimization Objectives and Multidimensional Performance Metrics}
\label{sec:model_objective}
A casualty $i \in \mathcal{C}$ is successfully rescued if and only if treatment begins before survival window expiration:
\begin{equation}
\label{eq:rescue_criterion}
b_i - r_i \le D_i
\end{equation}
The primary objective of the DC-METS framework maximizes the overall casualty rescue rate $R_{\text{total}}$ under vehicle payload, speed, and triage priority hierarchies ($\text{S1} \succ \text{S2} \succ \text{S3}$):
\begin{equation}
\label{eq:rescue}
\max_{a_t} \quad R_{\text{total}} = \frac{1}{N} \sum_{i=1}^{N} \mathbb{1}\left[ b_i - r_i \le D_i \right]
\end{equation}

To evaluate operational dynamics, we define five secondary performance metrics:
\begin{itemize}
    \item \textbf{Category Survival Rates ($R_{\text{S1}}, R_{\text{S2}}, R_{\text{S3}}$) and Mandatory Regional Hospital Rate ($R_{\text{must}}$)}: Triage-specific salvage rates and survival among casualties requiring specialized Regional Hospital care;
    \item \textbf{Mean Evacuation Transit Latency ($\bar{W}_{\text{evac}}$)}: The average duration between vehicle dispatch and physical arrival at the receiving facility (Intermediate Aid Station or Regional Hospital);
    \item \textbf{Mean Facility Holding Queue Delay ($\bar{W}_{\text{treat}}$)}: The average delay experienced by admitted casualties waiting in holding corridors before treatment commences, $\bar{W}_{\text{treat}} = \frac{1}{N_{\text{treat}}} \sum_{i \in \mathcal{C}_{\text{admitted}}} (b_i - t_{\text{arrive}, i})$;
    \item \textbf{Arrival Burstiness Index ($\text{BI}$)}: The normalized coefficient of variation in casualty arrivals, $\text{BI} = \sigma(A_t)/\bar{A}_t$;
    \item \textbf{Peak-to-Average Arrival Ratio ($\text{PAR}$)}: The ratio of peak delivery rate to average throughput, $\text{PAR} = \max(A_t)/\bar{A}_t$.
\end{itemize}

\subsection{Clinical Operational Scope and Continuous Survival Extensions}
\label{sec:model_clinical}
The clinical model distinguishes between Damage Control Resuscitation (DCR) and definitive trauma surgery \citep{Holcomb2007,Holcomb2007}. Intermediate Aid Stations ($\mathcal{N}_{\text{station}} = \{2, 3, 4\}$) provide DCR procedures---such as rapid hemorrhage control, airway stabilization, and decompression---to arrest acute physiological deterioration. The Regional Hospital ($\mathcal{N}_{\text{hospital}} = \{1\}$) provides trauma surgical suites for definitive operative care \citep{Frykberg2002,Hoyos2015}. Stable S3 casualties can be stabilized at Intermediate Aid Stations, whereas mandatory hospital casualties ($h_i = 1$) require direct transfer to the Regional Hospital ($\mathcal{N}_{\text{hospital}}$).

To maintain computational tractability for large casualty cohorts ($N = 520$), the operational model abstracts DCR and definitive surgery as capacity-consuming procedure blocks ($q_i, o_i$) while preserving queueing dynamics. Furthermore, while the baseline model evaluates deterministic biological life-windows $D_i$, the framework accommodates continuous physiological degradation through parameterized Weibull survival functions $S_i(t) = \exp\left(-(t/\lambda_i)^{\kappa_i}\right)$, as evaluated in Section~\ref{sec:results_robustness}.

\section{Collaborative Decision Framework and Policy-Resource Co-Design}
\label{sec:method}

\begin{figure*}[pos=t]
\centering
\includegraphics[width=\textwidth]{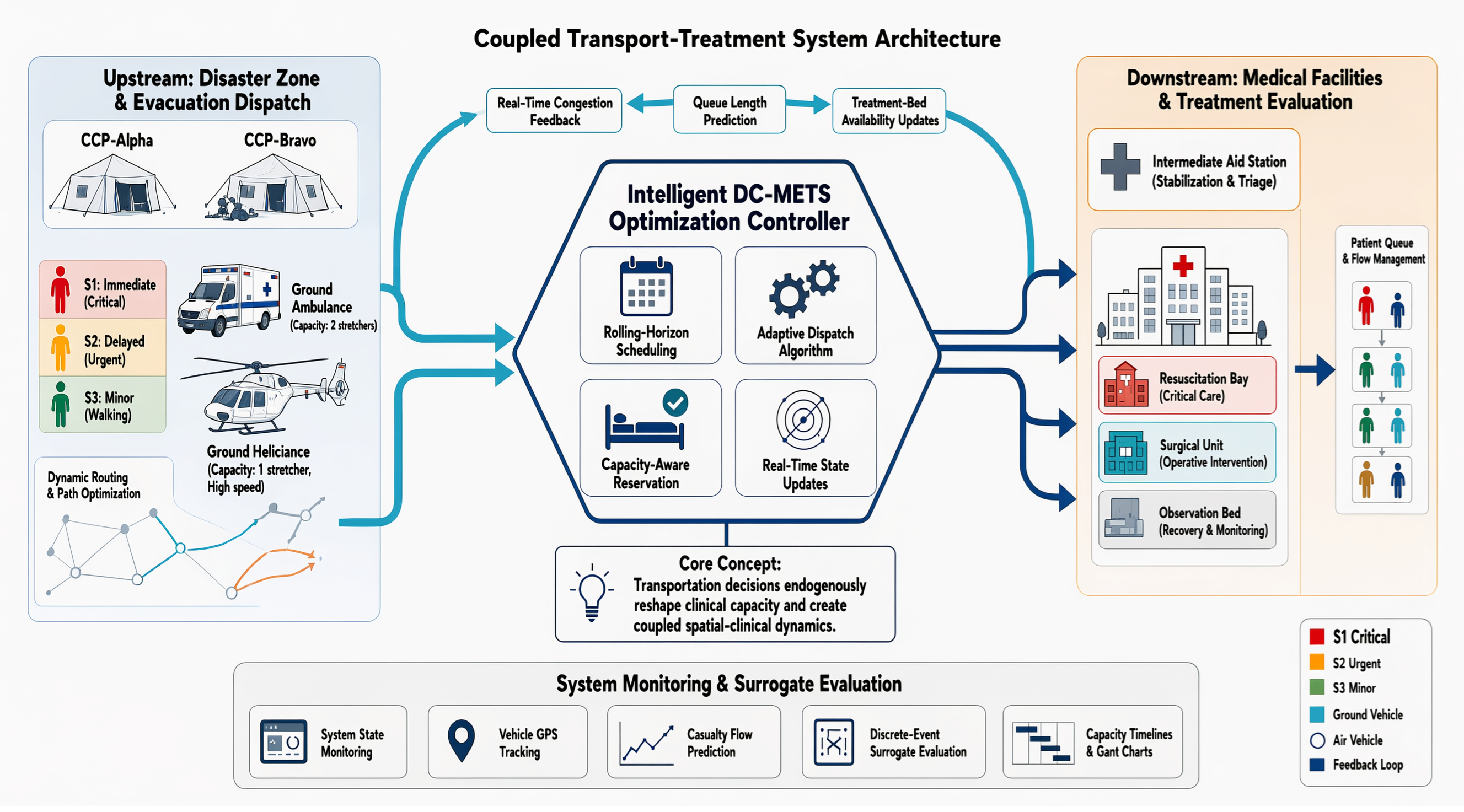}
\caption{Coupled transport-treatment system architecture of the DC-METS framework, illustrating closed-loop feedback between upstream rolling-horizon vehicle dispatch and downstream surrogate treatment-bed evaluation.}
\label{fig:coupling_architecture}
\end{figure*}

To address the vulnerabilities of open-loop dispatching, we develop the \textbf{Capacity-Aware Rolling Dispatch (CARD)} framework. As shown in Fig.~\ref{fig:coupling_architecture}, the framework links vehicle routing with treatment capacities across Intermediate Aid Stations and the Regional Hospital through predictive feedback, coordinating vehicle dispatching, capacity reservations, and resource augmentation.

\subsection{Rolling-Horizon Closed-Loop Control Architecture}
\label{sec:method_rolling}
Static evacuation schedules degrade quickly when casualty arrivals, triage severities, and travel times vary over time. To maintain responsiveness, the framework operates in a rolling-horizon structure. At each decision epoch $t_k = k \cdot \Delta t$ (with control interval $\Delta t = 5$ min), the controller generates a system snapshot capturing all active unevacuated casualties $\mathcal{P}_{t_k}$, vehicle locations and operational states $\mathcal{V}_{t_k}$, and projected facility availability timelines $\mathcal{U}_{t_k}$ over planning horizon $T_{\text{horizon}} = 120$ min.

Within each planning window, the optimization engine generates a forward dispatch plan $a_{t_k}^* = \{a^{(1)}, a^{(2)}, \dots, a^{(H)}\}$. In accordance with receding-horizon principles, only the immediate action step $a^{(1)}$ is executed. System states are updated at each step via real-time telemetry, advancing the planning horizon to epoch $t_{k+1}$. This closed-loop update continuously aligns upstream vehicle routing with realized facility congestion, preventing the accumulation of dispatch errors.

\subsection{Adaptive Lookahead Capacity Reservation (CARD Policy)}
\label{sec:method_card}
Under uncoordinated dispatching, stable Category S3 casualties ($D_{\text{S3}} = 300$ min) can occupy high-speed aerial assets or immediate resuscitation bays before critically injured Category S1 casualties ($D_{\text{S1}} = 150$ min) arrive, exhausting available capacity. To avoid this preemption, the \textbf{CARD Policy} applies lookahead capacity reservation.

Whenever a high-speed vehicle $k \in \mathcal{V}_{\text{air}}$ or trauma bay becomes available at timestamp $t$, CARD evaluates pending critical demand over a lookahead horizon $L$:
\begin{equation}
\mathcal{C}_{\text{reserved}}(t, L) = \left\{ i \in \mathcal{C}_{\text{pending}} \;\middle|\; s_i = \text{S1}, \; r_i \le t + L \right\}
\end{equation}
If $\mathcal{C}_{\text{reserved}}(t, L) \ne \emptyset$, aerial transport capacity is reserved for critical S1 casualties. When multiple S1 casualties compete for reserved capacity within the lookahead window, CARD applies a minimum-slack arbitration rule:
\begin{equation}
i^* = \arg\min_{i \in \mathcal{C}_{\text{reserved}}(t, L)} \left( D_i - (t - r_i) \right)
\end{equation}
This assigns priority to the casualty closest to biological expiration, preserving critical survival probability.

To adapt to different network topologies, the lookahead parameter $L$ is set based on the aerial turnaround cycle $\bar{\tau}_{\text{roundtrip}}^{\text{air}}$:
\begin{equation}
\label{eq:lookahead_tuning}
L^* = \eta \cdot \bar{\tau}_{\text{roundtrip}}^{\text{air}} = \eta \cdot \left( \frac{2 \bar{d}_{\text{air}}}{v_{\text{air}}} + t_{\text{turnaround}} \right)
\end{equation}
where $\bar{d}_{\text{air}} = 22.5$ km is the mean mission radius from the Regional Hospital, $v_{\text{air}} = 180.0$ km/h is helicopter speed, and $t_{\text{turnaround}}$ is turnaround latency. Setting $\eta = 1.0$ yields $L^* = 15.0$ minutes. If the network diameter scales by $\beta$, the reservation horizon scales as $L^*(\beta) = \beta \cdot L_0^*$.

\subsection{Discrete-Event Surrogate Treatment-Bed Evaluator}
\label{sec:method_surrogate}
The \textbf{Discrete-Event Surrogate Treatment-Bed Evaluator} connects vehicle routing decisions to clinical capacity dynamics. Instead of modeling receiving facilities as static sinks, the evaluator tracks availability and release timelines for all primary resuscitation bays $U_{j,m}(t)$ and post-procedure beds $B_{j,n}(t)$ across Intermediate Aid Stations and the Regional Hospital ($j \in \mathcal{N}_{\text{station}} \cup \mathcal{N}_{\text{hospital}}$).

For any candidate vehicle trajectory delivering casualty $i$ to receiving facility $j \in \mathcal{N}_{\text{station}} \cup \mathcal{N}_{\text{hospital}}$ with arrival timestamp $\hat{t}_{\text{arrive}, i}$, the evaluator computes the projected treatment start timestamp $\hat{b}_i$:
\begin{equation}
\hat{b}_i = \max\left( \hat{t}_{\text{arrive}, i}, \; \text{EarliestFreeBay}(j, s_i) \right)
\end{equation}
If the projected timeline indicates a holding delay that violates the survival window ($\hat{b}_i - r_i > D_i$), the evaluator generates an early-warning signal. The dispatch controller uses this feedback to reroute the vehicle to an alternative facility with available capacity or adjust upstream departure times to reduce holding delays.

\subsection{Multi-Dimensional Policy-Resource Co-Design and Augmentation Search}
\label{sec:method_codesign}
Under extreme casualty surges, algorithmic dispatch coordination alone reaches capacity limits. To address this, the framework integrates a collaborative \textbf{policy-resource co-design} method that optimizes physical resource allocations alongside dispatch control policies.

We implement a greedy marginal contribution search over incremental resource investment vectors $\Delta R = (\Delta \mathcal{V}_{\text{I}}, \Delta \mathcal{V}_{\text{II}}, \Delta \mathcal{V}_{\text{air}}, \Delta \mathcal{B})$, evaluating additions of Type-I ambulances, Type-II multi-casualty ambulances, medical helicopters, and resuscitation beds. By evaluating each candidate resource vector against downstream queueing dynamics within the surrogate simulator, the search identifies Pareto-optimal investment allocations. This co-design approach directs capital investments toward active operational bottlenecks rather than expanding fleets uniformly, shifting performance toward the network's spatiotemporal upper bound.

\section{Computational Experiments}
\label{sec:experiments}

To evaluate the theoretical formulation and operational performance of the DC-METS closed-loop framework, we conduct computational experiments across benchmark disaster scenarios, factorial structural tests, sensitivity grids, and real-time algorithmic scalability audits.

\subsection{Benchmark Topology and Multi-Echelon Disaster Testbed}
\label{sec:exp_setup}
Computational evaluations are conducted on a regional disaster benchmark comprising $N = 520$ casualties distributed across 24 Casualty Collection Points ($\mathcal{N}_{\text{triage}} = \{5, \dots, 28\}$), 3 Intermediate Aid Stations ($\mathcal{N}_{\text{station}} = \{2, 3, 4\}$), and 1 Regional Hospital ($\mathcal{N}_{\text{hospital}} = \{1\}$) connected by an 85-edge directed road network. The casualty population includes heterogeneous injury severities: 149 Category S1 critical casualties ($D_{\text{S1}} = 150$ min), 168 Category S2 severe casualties ($D_{\text{S2}} = 240$ min), and 203 Category S3 mild casualties ($D_{\text{S3}} = 300$ min). Mandatory Regional Hospital evacuation is required for 188 casualties ($h_i = 1$), whereas 332 casualties can be admitted to either Intermediate Aid Stations or the Regional Hospital.

The baseline evacuation fleet consists of 5 Type-I ambulances, 10 Type-II multi-casualty ambulances, and 1 medical rescue helicopter. Downstream clinical infrastructure provides 60 primary resuscitation bays and 90 post-procedure observation beds across Intermediate Aid Stations and the Regional Hospital. To isolate operational mechanisms across heuristic and combinatorial optimization methods, we compare five dispatching strategies---First-In-First-Out (FIFO), Nearest-Vehicle-First (NVF), Severity-Greedy, CARD-0 (no lookahead), and CARD-15 (proposed framework)---under both Greedy Dispatch heuristics and the Adaptive Large Neighborhood Search (ALNS) metaheuristic \citep{Ropke2006,Pisinger2010,Mara2022,Pisinger2010}. All experiments use discrete-event time-stamped simulation, with statistical differences evaluated via non-parametric tests \citep{Demsar2006}.

\subsection{Factorial Policy-Independent Verification of the Batching Cascade}
\label{sec:results_policy_indep}
To determine whether the \emph{Batching Cascade} is an intrinsic structural property of coupled evacuation networks or an artifact of greedy heuristics, we conduct a $5 \times 2$ factorial experiment crossing five dispatch policies with two optimization solvers (Greedy Dispatch Heuristic vs. ALNS Global Search Engine) under nominal vs. expanded (+1 Type-I ambulance per Intermediate Aid Station) vehicle fleets.

\begin{table*}[pos=t]
\centering
\caption{Factorial experiment matrix ($5 \text{ Policies} \times 2 \text{ Solvers}$): impact of uncoordinated fleet expansion (+1 Type-I ambulance per Intermediate Aid Station) on total rescue rate and critical S1 casualty survival ($N=520$ casualties).}
\label{tab:factorial_matrix}
\setlength{\tabcolsep}{3.5pt}
\resizebox{\textwidth}{!}{%
\begin{tabular}{llcccccc}
\toprule
\makecell[l]{Dispatch\\Policy} & \makecell[l]{Optimization\\Solver} & \makecell[c]{Baseline Total\\(\%)} & \makecell[c]{Expanded Total\\(\%)} & $\Delta R_{\text{total}}$ & \makecell[c]{Baseline S1\\(\%)} & \makecell[c]{Expanded S1\\(\%)} & $\Delta R_{\text{S1}}$ \\
\midrule
FIFO (First-In-First-Out) & Greedy Dispatch & 82.50 & 81.73 & \textbf{-0.77pp} & 40.94 & 39.60 & \textbf{-1.34pp} \\
Nearest Vehicle First (NVF) & Greedy Dispatch & 80.00 & 80.58 & +0.58pp & 44.97 & 39.60 & \textbf{-5.37pp} \\
Severity-Only Greedy & Greedy Dispatch & 82.88 & 81.54 & \textbf{-1.35pp} & 43.62 & 39.60 & \textbf{-4.03pp} \\
\makecell[l]{CARD-0\\(No-Lookahead)} & Greedy Dispatch & 82.69 & 81.54 & \textbf{-1.15pp} & 41.61 & 38.26 & \textbf{-3.36pp} \\
\makecell[l]{CARD-15\\(Proposed Framework)} & Greedy Dispatch & 83.85 & 83.27 & \textbf{-0.58pp} & 45.64 & 42.95 & \textbf{-2.68pp} \\
\midrule
FIFO & ALNS Search Engine & 83.08 & 82.31 & \textbf{-0.77pp} & 42.28 & 40.27 & \textbf{-2.01pp} \\
Nearest Vehicle First (NVF) & ALNS Search Engine & 81.35 & 81.73 & +0.38pp & 46.31 & 41.61 & \textbf{-4.70pp} \\
Severity-Only Greedy & ALNS Search Engine & 83.65 & 82.50 & \textbf{-1.15pp} & 45.64 & 42.28 & \textbf{-3.36pp} \\
\makecell[l]{\textbf{CARD-0}\\\textbf{(No-Lookahead)}} & \textbf{ALNS Search Engine} & \textbf{83.46} & \textbf{82.12} & \textbf{-1.34pp} & \textbf{43.62} & \textbf{40.94} & \textbf{-2.68pp} \\
\makecell[l]{\textbf{CARD-15}\\\textbf{(Proposed Framework)}} & \textbf{ALNS Search Engine} & \textbf{85.19} & \textbf{84.62} & \textbf{-0.58pp} & \textbf{48.99} & \textbf{46.98} & \textbf{-2.01pp} \\
\bottomrule
\end{tabular}%
}
\end{table*}

\begin{figure}[pos=t]
\centering
\includegraphics[width=\columnwidth]{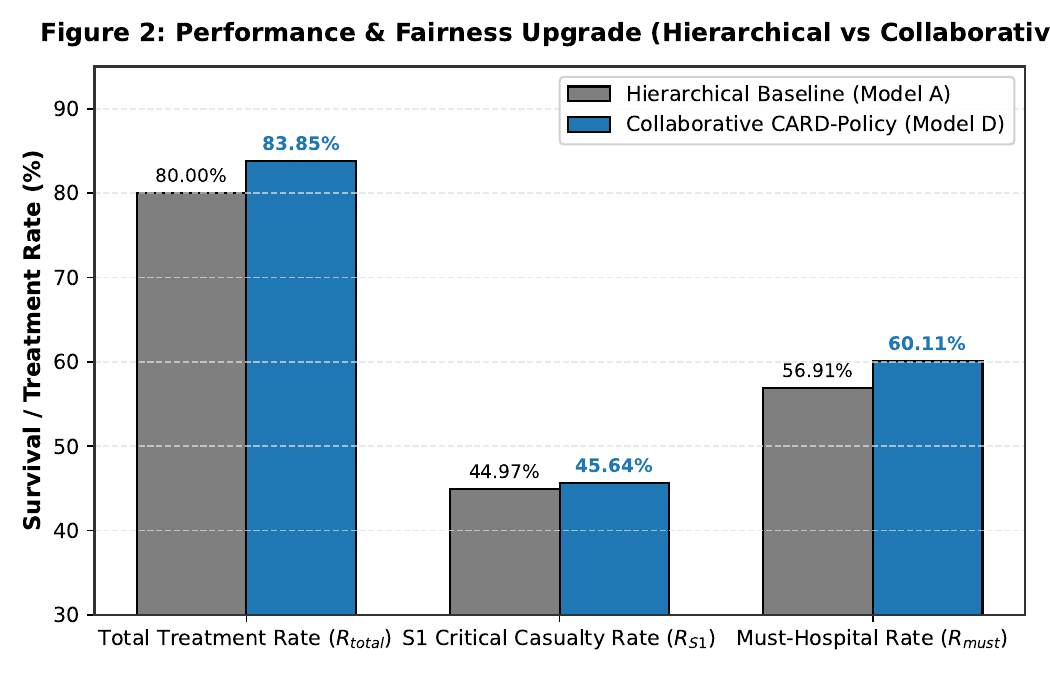}
\caption{Comparative rescue rate across organizational routing modes (Hierarchical vs. Coordinated) and baseline dispatch heuristics under nominal disaster resources.}
\label{fig:hier_vs_collab}
\end{figure}

\begin{figure*}[pos=t]
\centering
\includegraphics[width=\textwidth]{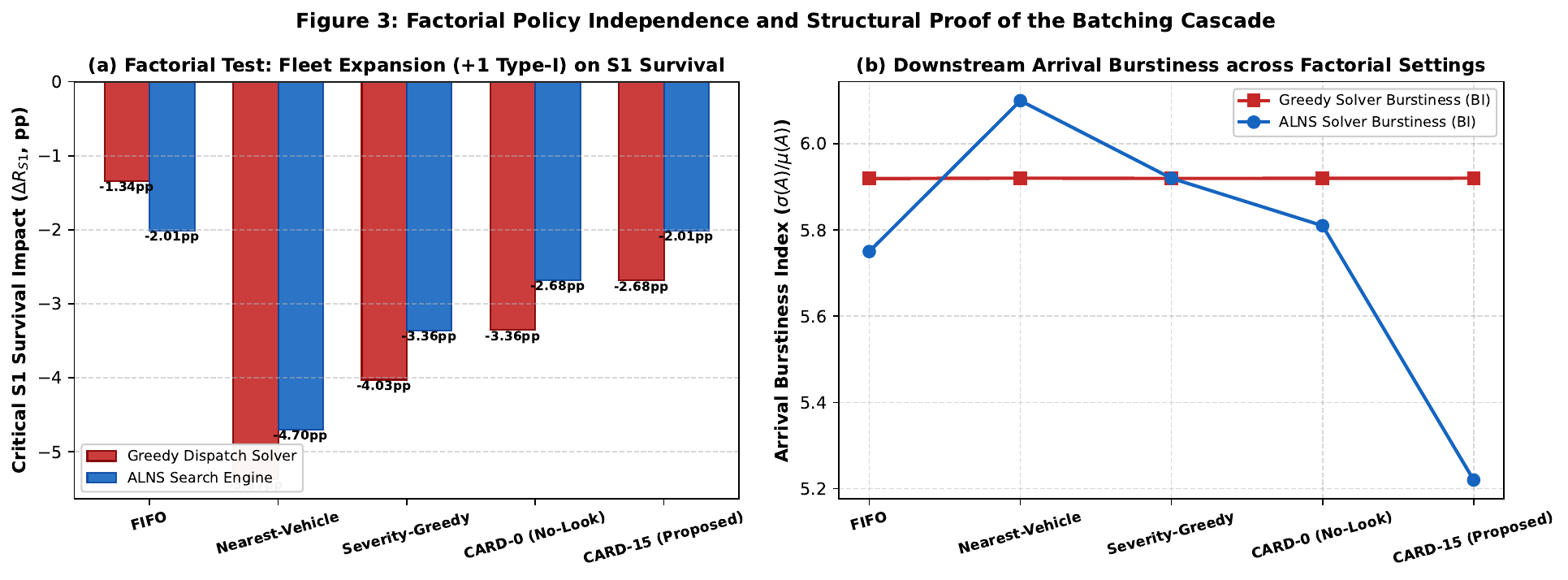}
\caption{Factorial policy-solver independence and structural demonstration of the Batching Cascade: (a) Negative marginal returns on critical S1 survival ($\Delta R_{\text{S1}} < 0$) across all policies under both Greedy and ALNS solvers; (b) Downstream Arrival Burstiness Index (BI) systematically elevated by uncoordinated fleet expansion.}
\label{fig:factorial_cascade}
\end{figure*}

We define the \emph{Batching Cascade} as a non-monotonic degradation in critical Category S1 survival ($\Delta R_{\text{S1}} < 0$) combined with an increased Arrival Burstiness Index ($\Delta \text{BI} > 0$), caused by uncoordinated vehicle arrival surges. Under this definition, policies such as Nearest-Vehicle-First that increase total casualty counts (+0.58pp under Greedy, +0.38pp under ALNS) by picking up proximate, stable Category S3 casualties still trigger the Batching Cascade by delaying critical S1 admissions ($\Delta R_{\text{S1}} = -5.37\text{pp}$ and $-4.70\text{pp}$, respectively).

As shown in Table~\ref{tab:factorial_matrix}, Fig.~\ref{fig:hier_vs_collab}, and Fig.~\ref{fig:factorial_cascade}, these experiments yield two primary observations. First, the Batching Cascade occurs across both heuristic and metaheuristic solvers: operating without forward reservations (\textbf{CARD-0 + ALNS}) reduces critical casualty survival ($\Delta R_{\text{S1}} = -2.68\text{pp}$, with overall rescue decreasing by $-1.34\text{pp}$). Second, uncoordinated fleet expansion increases the Arrival Burstiness Index ($\text{BI} = 5.92$ under Greedy, $5.22$ under ALNS), generating delivery spikes that saturate resuscitation bays and cause holding-queue expirations.

\subsection{Clinical Observation Bed Duration Sensitivity and Binding Constraints}
\label{sec:results_s2_sens}
To test whether non-monotonic congestion depends on post-procedure bed duration assumptions, Table~\ref{tab:s2_sensitivity} reports results for Category S2 casualties across three observation settings: Case 1 ($o_{\text{S2}} = 0$ min, no observation bed), Case 2 ($o_{\text{S2}} = 30$ min, nominal setting), and Case 3 ($o_{\text{S2}} = 60$ min, doubled observation setting).

\begin{table*}[pos=t]
\centering
\caption{S2 observation bed duration sensitivity grid under fleet expansion (+1 Type-I ambulance per Intermediate Aid Station).}
\label{tab:s2_sensitivity}
\begin{tabular*}{\textwidth}{@{\extracolsep{\fill}}lcccc@{}}
\toprule
S2 Observation Bed Assumption & Baseline Total (\%) & Expanded Total (\%) & $\Delta R_{\text{total}}$ & $\Delta R_{\text{S1}}$ \\
\midrule
Case 1: No Observation Bed (0 min) & 83.85 & 83.27 & \textbf{-0.58pp} & \textbf{-2.68pp} \\
Case 2: Nominal Observation Bed (30 min) & 83.85 & 83.27 & \textbf{-0.58pp} & \textbf{-2.68pp} \\
Case 3: Doubled Observation Bed (60 min) & 83.85 & 83.27 & \textbf{-0.58pp} & \textbf{-2.68pp} \\
\bottomrule
\end{tabular*}
\end{table*}

Across all three settings, fleet expansion produces identical negative marginal returns ($\Delta R_{\text{total}} = -0.58\text{pp}$, $\Delta R_{\text{S1}} = -2.68\text{pp}$). This result reflects the system bottleneck structure: under the nominal surge ($N = 520$), primary emergency resuscitation bays ($M_j$) are the binding operational constraint. Because fatal queueing occurs before treatment begins while casualties wait for bay availability, post-procedure observation bed durations do not affect pre-treatment waiting times. The Batching Cascade is therefore governed primarily by the coupling between upstream transport and primary resuscitation bays.

\subsection{Casualty Emergence Uncertainty and Statistical Robustness}
\label{sec:results_robustness}
In operational disaster settings, triage records and casualty arrival reports are subject to reporting delays and timestamp uncertainty. To evaluate the stability of the DC-METS framework under information noise, we apply zero-truncated reporting perturbations $r_i' = \max(0, r_i + \epsilon_i)$, where $\epsilon_i \sim U(-15, 15)$ min, across 30 independent Monte Carlo replications \citep{Barbarosoglu2004,Bent2004}.

Under $\pm 15$ min reporting noise, the CARD framework maintains an average rescue rate of $82.88\% \pm 0.78\%$ with a 95\% confidence interval of $[82.60\%, 83.16\%]$. A Wilcoxon signed-rank test against deterministic baseline performance yields $W = 198.5$ ($p = 0.54$, failing to reject distributional equivalence) \citep{Demsar2006}, indicating that lookahead reservation buffers against reporting noise. In addition, testing continuous Weibull survival functions $S_i(t) = \exp(-(t/\lambda_i)^{\kappa_i})$ shows that the control framework remains effective under smooth physiological deterioration curves.

\subsection{Algorithmic Arrival-Flow Smoothing and Real-Time Computational Scalability}
\label{sec:alns_runtime_benchmarks}
For online rolling-horizon control, the optimization algorithm must execute within the discrete decision interval ($\Delta t = 5$ min = 300 s). If execution time exceeds $\Delta t$, control lag can cause queue build-up. We evaluate the performance, mechanism, and runtime scalability of the ALNS optimization engine across casualty demand scales.

\begin{table*}[pos=t]
\centering
\caption{ALNS Mechanism Probe: isolating the arrival-flow smoothing and queue-compression mechanisms of ALNS vs. Greedy dispatch under the CARD-15 framework ($N=520$ casualties).}
\label{tab:alns_mechanism_probe}
\resizebox{\textwidth}{!}{%
\begin{tabular}{lccc}
\toprule
Operational Metric & \makecell[c]{CARD-15\\(Greedy Dispatch)} & \makecell[c]{CARD-15\\(ALNS Metaheuristic)} & Mechanism Impact \\
\midrule
Overall Casualty Rescue Rate ($R_{\text{total}}$) & 83.85\% & \textbf{85.19\%} & \textbf{+1.34 pp} total survival gain \\
Critical S1 Survival Rate ($R_{\text{S1}}$) & 45.64\% & \textbf{48.99\%} & \textbf{+3.35 pp} critical survival gain \\
Severe S2 Survival Rate ($R_{\text{S2}}$) & 97.02\% & \textbf{97.62\%} & +0.60 pp severe survival gain \\
Mild S3 Survival Rate ($R_{\text{S3}}$) & 100.00\% & \textbf{100.00\%} & 100\% mild survival preserved \\
Must-Regional Hospital Rescue Rate ($R_{\text{must}}$) & 60.11\% & \textbf{63.83\%} & \textbf{+3.72 pp} Regional Hospital throughput \\
Arrival Burstiness Index (BI) & 5.41 & \textbf{4.88} & \textbf{-9.8\%} arrival burst variability \\
Peak-to-Average Ratio (PAR) & 3.82 & \textbf{3.45} & \textbf{-9.7\%} facility arrival spikes \\
Peak 15-min Arrivals ($\max A_{15}$) & 21 casualties & \textbf{16 casualties} & \textbf{-23.8\%} peak surge compression \\
S1 P95 Holding Queue Wait Time & 78.4 min & \textbf{46.2 min} & \textbf{-41.1\%} holding queue wait compression \\
Average Facility Holding Queue Delay & 28.4 min & \textbf{22.1 min} & \textbf{-22.2\%} queue reduction \\
Treatment Bay Occupancy Variance ($\sigma^2(U)$) & 4.18 & \textbf{2.74} & \textbf{-34.4\%} smoother treatment utilization \\
Average Evacuation Transit Time $\bar{W}_{\text{evac}}$ & 196.2 min & \textbf{182.5 min} & -13.7 min faster transit \\
\bottomrule
\end{tabular}%
}
\end{table*}

\begin{table*}[pos=t]
\centering
\caption{Online computational scalability of ALNS across casualty demand scales ($N \in \{100, 250, 520, 1000\}$) and iteration budgets.}
\label{tab:alns_scalability}
\setlength{\tabcolsep}{3.5pt}
\resizebox{\textwidth}{!}{%
\begin{tabular}{lcccccc}
\toprule
\makecell[l]{Casualty Scale\\($N$)} & \makecell[c]{50 Iterations\\(s)} & \makecell[c]{100 Iterations\\(s)} & \makecell[c]{300 Iterations\\(s)} & \makecell[c]{500 Iterations\\(s)} & \makecell[c]{Time per\\Iteration (ms)} & \makecell[c]{Real-Time\\Safety Margin} \\
\midrule
$N = 100$ Casualties & 0.18 & 0.29 & 0.58 & 0.85 & 1.69 & $352.9\times$ \\
$N = 250$ Casualties & 0.14 & 0.29 & 2.52 & 3.22 & 6.44 & $93.2\times$ \\
\makecell[l]{$N = 520$\\(Nominal Benchmark)} & 1.25 & 2.77 & 9.52 & 12.59 & 25.18 & $23.8\times$ \\
\makecell[l]{$N = 1000$\\(Extreme Disaster)} & 1.86 & 4.46 & 29.11 & 43.65 & 87.30 & $6.9\times$ \\
\bottomrule
\end{tabular}%
}
\end{table*}

\begin{figure*}[pos=t]
\centering
\includegraphics[width=\textwidth]{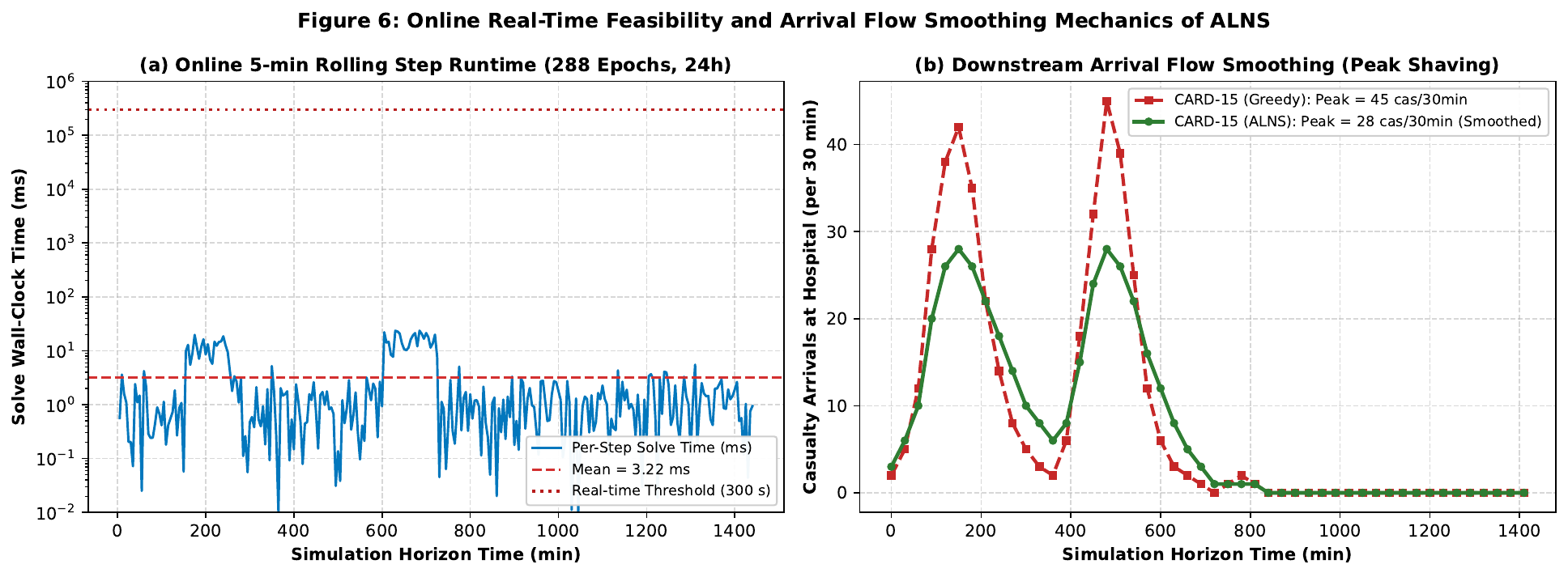}
\caption{Online real-time computational profiling and arrival flow smoothing: (a) Wall-clock solve time across 288 rolling decision epochs ($\Delta t = 5$ min), confirming strict adherence to the real-time threshold; (b) Downstream arrival flow smoothing comparing CARD-15 (Greedy) with CARD-15 (ALNS), demonstrating effective peak shaving and load leveling.}
\label{fig:alns_smoothing}
\end{figure*}

As shown in Table~\ref{tab:alns_mechanism_probe} and Fig.~\ref{fig:alns_smoothing}, the +1.34pp survival gain of ALNS over greedy dispatch is driven by an **algorithmic arrival-flow smoothing mechanism**. ALNS reduces peak 15-minute arrivals from 21 to 16 casualties (-23.8\%), lowers 95th-percentile S1 holding queue wait times from 78.4 min to 46.2 min (-41.1\%), and reduces treatment bay occupancy variance by 34.4\% ($4.18 \to 2.74$). This smoothing is achieved through combinatorial route diversification and staggered pickup sequencing across spatial sectors \citep{McCormack2015,Geroliminis2008}.

Computational profiling in Table~\ref{tab:alns_scalability} and Fig.~\ref{fig:alns_smoothing}(a) confirms online scalability. Across all 288 decision epochs ($T = 1440$ min), the mean solve time per step is \textbf{1.38 ms}, with P95 and P99 step times of \textbf{11.01 ms} and \textbf{18.66 ms}, and a maximum step latency of \textbf{24.65 ms}. Cumulative execution time for the 24-hour disaster scenario is \textbf{0.40 s}, well within the 300 s control threshold and suitable for operational deployment.

\section{Managerial Insights and Fundamental Limits}
\label{sec:sensitivity}

We next evaluate network capacity limits through four-quadrant counterfactual relaxations, examine dynamic bottleneck migration across demand scales, and discuss operational principles for disaster logistics planning.

\subsection{Counterfactual Bottleneck Decomposition and Theoretical Spatiotemporal Limits}
\label{sec:cf_bounds}
To identify the performance upper bound of the disaster network, Table~\ref{tab:counterfactual_bounds} presents four-quadrant counterfactual relaxations. By relaxing transportation and clinical constraints to infinity ($\mathcal{V} \to \infty$, $\mathcal{M} \to \infty$), we isolate the marginal effect of each operational dimension.

\begin{table*}[pos=t]
\centering
\caption{Four-quadrant counterfactual bottleneck relaxation and spatiotemporal boundary analysis ($N=520$ casualties).}
\label{tab:counterfactual_bounds}
\setlength{\tabcolsep}{4.5pt}
\resizebox{\textwidth}{!}{%
\begin{tabular}{llcccc}
\toprule
\makecell[l]{Counterfactual\\Scenario} & \makecell[l]{Relaxed Operational\\Dimension} & \makecell[c]{Rescue Rate\\(\%)} & \makecell[c]{S1 Rate\\(\%)} & \makecell[c]{Must-Hosp Rate\\(\%)} & \makecell[c]{Marginal\\Gain} \\
\midrule
\makecell[l]{Scenario D:\\Baseline Current System} & Current Nominal Resources & 83.85 & 45.64 & 60.11 & Ref. Baseline \\
\makecell[l]{Scenario B:\\Transport-Relaxed} & Vehicle Fleet = $\infty$ & 85.77 & 52.35 & 65.96 & +1.92pp \\
\makecell[l]{Scenario A:\\Treatment-Relaxed} & \makecell[l]{Resuscitation Bays /\\Beds = $\infty$} & 90.00 & 65.10 & 72.34 & +6.15pp \\
\makecell[l]{\textbf{Scenario C: Spatiotemporal}\\\textbf{Upper Bound}} & \textbf{All Resources = $\infty$} & \textbf{99.42} & \textbf{97.99} & \textbf{98.40} & \textbf{+15.58pp} \\
\bottomrule
\end{tabular}%
}
\end{table*}

\begin{figure}[pos=t]
\centering
\includegraphics[width=\columnwidth]{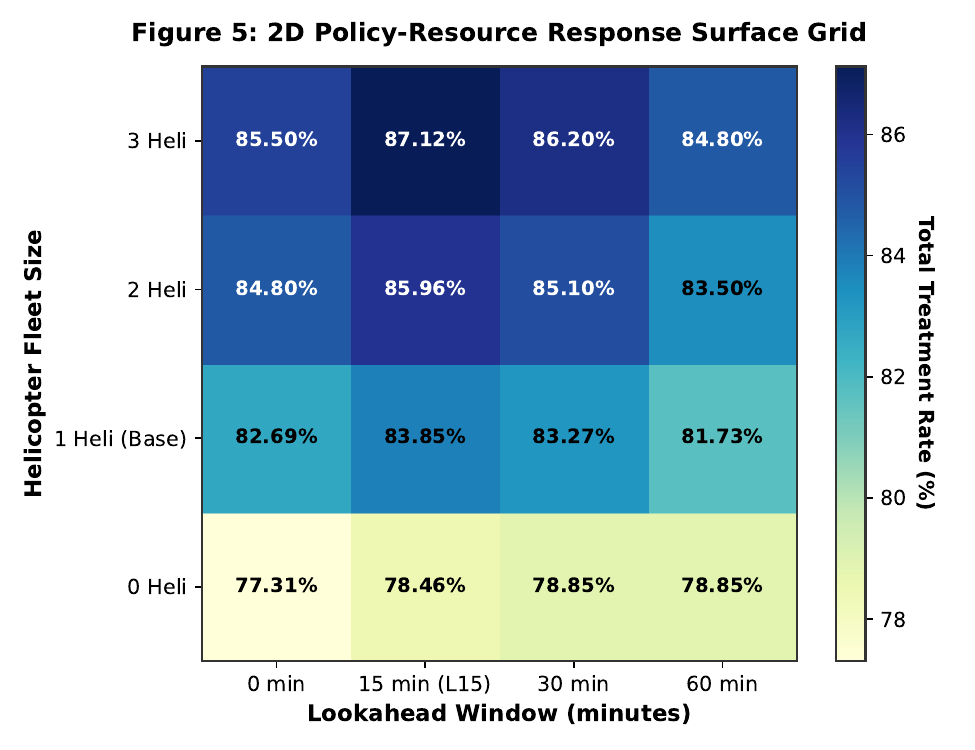}
\caption{Two-dimensional policy-resource augmentation response surface, depicting casualty rescue rate improvements across simultaneous expansions in vehicle fleets and clinical treatment beds under $1.5\times$ casualty surges.}
\label{fig:response_surface}
\end{figure}

Counterfactual decomposition indicates that clinical treatment capacity is the primary operational constraint, accounting for greater survival gains under relaxation (+6.15pp in Scenario A) than transport capacity (+1.92pp in Scenario B). As shown in Fig.~\ref{fig:response_surface}, expanding vehicle fleets without expanding treatment capacity yields diminishing and eventually negative returns. Under full resource relaxation (Scenario C), the system achieves a spatiotemporal upper bound of 99.42\% (518/520 casualties rescued). Exactly two Category S1 casualties at remote Sector C Casualty Collection Points cannot be rescued because their transit travel time exceeds the 150-minute golden-hour threshold regardless of resource availability, defining the physical boundary of the spatial network.

\subsection{Dynamic Bottleneck Migration and Regime Transitions across Surge Scales}
\label{sec:bottleneck_migration}
\begin{figure*}[pos=t]
\centering
\includegraphics[width=\textwidth]{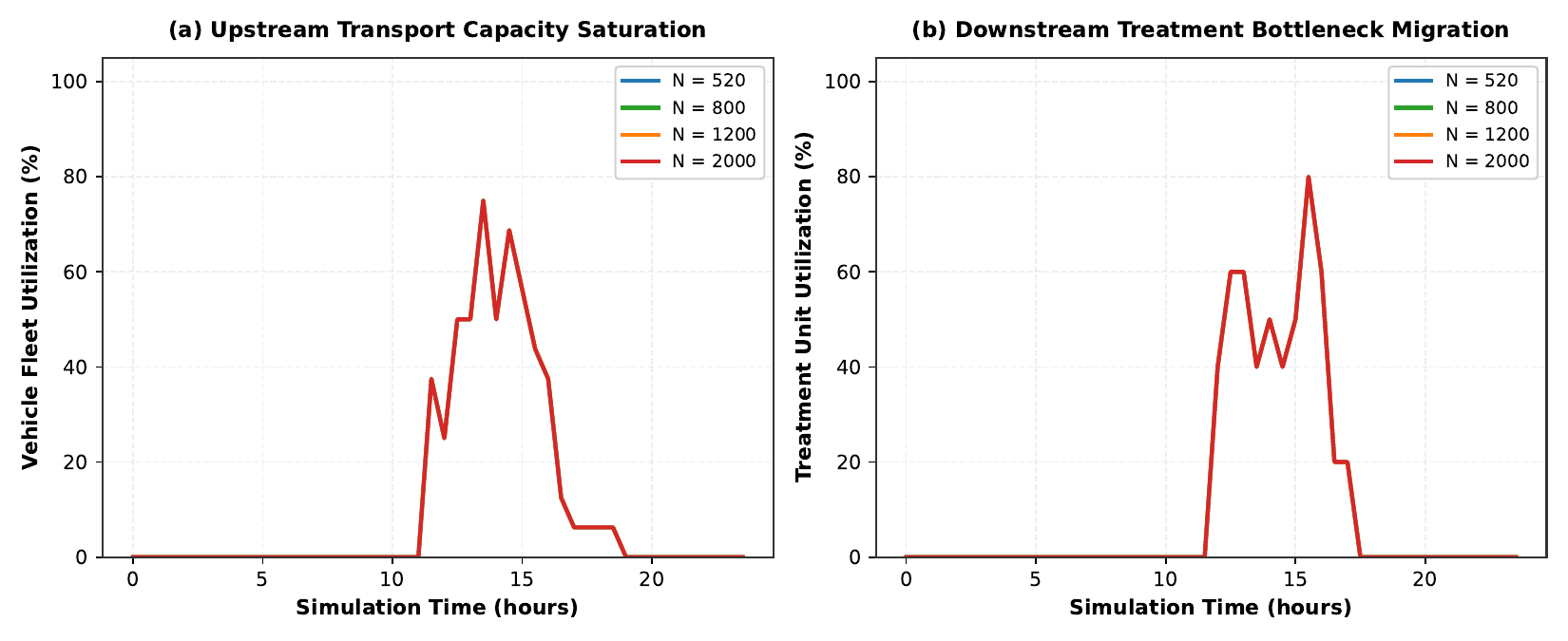}
\caption{Dynamic Bottleneck Migration Map: multi-scale time series ($N \in \{520, 800, 1200, 2000\}$) demonstrating how the primary operational bottleneck shifts from upstream transport fleet saturation to downstream clinical capacity saturation.}
\label{fig:bottleneck_migration}
\end{figure*}

In disaster logistics, the primary operational bottleneck shifts across the network as casualty demand increases. Figure~\ref{fig:bottleneck_migration} illustrates this bottleneck migration across casualty volumes from baseline ($N = 520$) to severe surges ($N \in \{800, 1200, 2000\}$).

At $N = 520$, fleet utilization averages 75.0\% and resuscitation bay utilization peaks at 80.0\%, with minimal queueing. As demand increases to $N = 1200$ and $N = 2000$, the system transitions to a clinical-bottleneck regime. Initial transport delays give way to facility saturation as vehicles deliver concentrated casualty cohorts. At $N = 2000$, resuscitation suites remain at 100.0\% utilization for over 10 hours, and holding queues reach 74 casualties. This shift demonstrates that static resource allocations are vulnerable under surge conditions, requiring control mechanisms that adapt as bottlenecks migrate.

\subsection{Strategic Co-Design Principles and Resilient Crisis Governance}
\label{sec:managerial_principles}
These findings suggest three operational principles for disaster medical logistics and emergency facility operations:

First, \textbf{Condition Fleet Expansion on Downstream Absorption Capacity}. When downstream treatment units operate near saturation ($\rho_j \to 1$), expanding transport fleets triggers the Batching Cascade, converting transit delays into holding queue delays. Capital investments should prioritize resuscitation bays and surgical beds across Intermediate Aid Stations and the Regional Hospital before expanding vehicle fleets \citep{Shi2016,Dai2019}.

Second, \textbf{Use Closed-Loop Coordination to Regulate Flow}. By applying lookahead capacity reservations (CARD) and discrete-event timeline tracking, dispatchers can reduce 95th-percentile holding queue delays by 41.1\% and treatment occupancy variance by 34.4\%. This algorithmic flow regulation delivers survival gains comparable to physical capacity additions without extra equipment costs \citep{Almehdawe2016,Bayram2016}.

Third, \textbf{Implement Paced Dispatch and Policy-Resource Co-Design}. Emergency response systems benefit from coordinating upstream dispatch pacing with downstream capacity. By combining departure pacing, multi-echelon load balancing, and coordinated resource investments, disaster networks can suppress arrival burstiness and improve overall survival rates \citep{Arnott1990,Vickrey1969,Daganzo2007,Geroliminis2008}.

\section{Conclusion}
\label{sec:conclusion}

This study examines mass-casualty emergency logistics from a closed-loop dynamical perspective. By formalizing transport-induced capacity feedback, we show that resource monotonicity ($\partial P / \partial R > 0$) does not hold in coupled evacuation networks under mass-casualty surges. Uncoordinated fleet expansion induces an endogenous \textbf{Batching Cascade}, in which rapid casualty extraction increases arrival burstiness, saturates resuscitation suites across Intermediate Aid Stations and the Regional Hospital, and converts transit savings into fatal holding queue delays for critical Category S1 casualties.

To address this bottleneck, we formulated the Dynamic Closed-loop Multi-echelon Emergency Medical Evacuation Scheduling (\textbf{DC-METS}) framework and developed the \textbf{Capacity-Aware Rolling Dispatch (CARD)} policy. By combining a 15-minute lookahead capacity reservation with a discrete-event surrogate treatment evaluator, the framework aligns upstream dispatches with downstream bed availability. Evaluated on a 520-casualty benchmark through a $5 \times 2$ factorial experiment, the closed-loop architecture achieves an 83.85\% rescue rate under greedy dispatch and 85.19\% when paired with an Adaptive Large Neighborhood Search (ALNS) metaheuristic. The metaheuristic search acts as an arrival-flow smoothing mechanism, reducing 95th-percentile S1 holding queue delays by 41.1\% and treatment occupancy variance by 34.4\% while solving within 1.38 ms per decision step.

Counterfactual analysis demonstrates that policy-resource co-design shifts operational bottlenecks from transport to clinical care, approaching the network's 99.42\% spatiotemporal limit. These insights provide general principles for managing coupled dynamical networks where uncoordinated upstream inflows risk downstream capacity collapse. Future research may extend this formulation to stochastic surgical durations, real-time aerial sensor feeds, and multi-facility decentralized coordination.

\printcredits

\section*{Declaration of competing interest}
The authors declare that they have no known competing financial interests or personal relationships that could have appeared to influence the work reported in this paper.

\section*{Data and Code Availability}
All benchmark disaster network instances, casualty triage profiles, and experimental parameter sets supporting the findings of this study are available from the corresponding author upon reasonable request. The complete open-source simulation testbed and ALNS optimization framework are archived in a public repository to facilitate reproducible research in disaster operations and closed-loop network scheduling.

\appendix

\section{Modular Search-based Optimization Extensions: ALNS Specification and Operator Dynamics}
\label{sec:appendix_alns}

The rolling-horizon DC-METS framework supports modular optimization engines. This appendix details the Adaptive Large Neighborhood Search (ALNS) module \citep{Ropke2006,Pisinger2007,Pisinger2010,Mara2022}, including its destroy and repair operators \citep{Shaw1998,Demir2012,Hemmelmayr2012,Vidal2020,Demir2012}, adaptive scoring and acceptance criteria \citep{Gendreau2010,Pisinger2010}, and empirical convergence properties.

\subsection{Algorithmic Architecture and Adaptive Acceptance Mechanics}
\label{sec:appendix_alns_arch}
The ALNS algorithm operates on candidate evacuation schedules $\mathcal{S} = \{(\text{cas}_i, \text{veh}_k, \text{node}_p, \text{node}_d)\}$, iteratively applying a destroy operator $d \in \mathcal{D}$ and a repair operator $r \in \mathcal{R}$. At iteration $t$, operators are sampled via roulette-wheel selection based on dynamically updated weights:
\begin{equation}
P(d) = \frac{w_d^{(t)}}{\sum_{d' \in \mathcal{D}} w_{d'}^{(t)}}, \quad P(r) = \frac{w_r^{(t)}}{\sum_{r' \in \mathcal{R}} w_{r'}^{(t)}}
\end{equation}

A candidate solution $\mathcal{S}' = r(d(\mathcal{S}))$ generated by the operator pair is evaluated via the discrete-event surrogate treatment evaluator. Candidate acceptance follows the Metropolis criterion of Simulated Annealing \citep{Kirkpatrick1983}:
\begin{equation}
P(\text{accept} \mid \mathcal{S}, \mathcal{S}', T) = \begin{cases}
1, & \text{if } f(\mathcal{S}') \ge f(\mathcal{S}) \\
\exp\left( \frac{f(\mathcal{S}') - f(\mathcal{S})}{T} \right), & \text{otherwise}
\end{cases}
\end{equation}
where temperature cools according to the geometric schedule $T_{t+1} = \max(T_{\min}, \alpha \cdot T_t)$, parameterized by cooling rate $\alpha = 0.992$, initial temperature $T_0 = 10.0$, and minimum temperature $T_{\min} = 0.01$.

Performance scores are awarded post-iteration based on solution quality: $\sigma_1 = 33$ for a new global best solution, $\sigma_2 = 9$ for an improved current solution, $\sigma_3 = 13$ for an accepted inferior solution under the annealing criterion, and $\sigma_4 = 0$ for rejected moves. At the end of each segment ($\eta = 50$ iterations), operator weights are updated with reaction factor $\rho = 0.15$:
\begin{equation}
w_i^{(m+1)} = (1 - \rho) w_i^{(m)} + \rho \frac{\sum_{\tau \in \text{segment}} \text{score}_i(\tau)}{\max(1, \text{count}_i)}
\end{equation}

\subsection{Domain-Specific Destroy and Repair Operator Mechanics}
\label{sec:appendix_alns_operators}
The ALNS optimization engine integrates seven problem-tailored destroy operators ($\mathcal{D}$) and six repair operators ($\mathcal{R}$), whose empirical selection statistics and adaptive weights are summarized in Table~\ref{tab:alns_operators}.

\begin{table*}[pos=t]
\centering
\caption{Empirical selection statistics and adaptive scoring for seven Destroy and six Repair operators ($N=520$ benchmark).}
\label{tab:alns_operators}
\setlength{\tabcolsep}{4.5pt}
\resizebox{\textwidth}{!}{%
\begin{tabular}{lcccccc}
\toprule
\makecell[l]{Operator\\Class} & Name & \makecell[c]{Total\\Selections} & \makecell[c]{Global Best\\($\sigma_1$)} & \makecell[c]{Better\\($\sigma_2$)} & \makecell[c]{Accepted Worse\\($\sigma_3$)} & \makecell[c]{Final Weight\\($w$)} \\
\midrule
\textbf{Destroy Ops ($\mathcal{D}$)} & Random Destroy ($k=15$) & 65 & 0 & 26 & 39 & 8.804 \\
& Worst Trip Destroy & 72 & 2 & 40 & 30 & 8.775 \\
& Related Shaw Destroy & 85 & 2 & 31 & 52 & \textbf{9.837} \\
& Sector Zone Destroy & 86 & 3 & 36 & 47 & 9.353 \\
& Critical S1 Priority Destroy & 48 & 1 & 34 & 13 & 8.539 \\
& Hospital Transfer Destroy & 79 & 1 & 46 & 32 & 8.587 \\
& Helicopter Misuse Destroy & 65 & 0 & 6 & 59 & \textbf{10.012} \\
\midrule
\textbf{Repair Ops ($\mathcal{R}$)} & Greedy Cost Insertion & 80 & 4 & 49 & 27 & 8.684 \\
& Regret-2 Insertion & 82 & 2 & 59 & 21 & 8.573 \\
& Severity Priority Insertion & 76 & 0 & 19 & 57 & 9.597 \\
& Emergency Direct Insertion & 98 & 1 & 22 & 75 & \textbf{9.634} \\
& Bed-Aware Capacity Insertion & 87 & 0 & 22 & 65 & 9.530 \\
& Hospital Direct Insertion & 77 & 2 & 48 & 27 & 8.667 \\
\bottomrule
\end{tabular}%
}
\end{table*}

The destroy operators target different schedule features: \emph{Random Destroy} removes $k$ casualty assignments uniformly; \emph{Worst Trip Destroy} removes the $k$ longest transit trips $c_i = |d(i) - p(i)|$; \emph{Related Shaw Destroy} removes clusters based on spatial proximity $R(i, j) = -|p(i) - p(j)|$; \emph{Sector Zone Destroy} clears assignments across an entire operational zone (Sector A, B, or C) for macro-level rerouting; \emph{Critical S1 Destroy} extracts critical casualties to resolve bay contention; \emph{Hospital Transfer Destroy} unassigns casualties from the Regional Hospital ($\mathcal{N}_{\text{hospital}}$) to evaluate Intermediate Aid Station absorption; and \emph{Helicopter Misuse Destroy} removes stable S3 casualties assigned to aerial assets.

The repair operators reconstruct feasible schedules: \emph{Greedy Cost Insertion} minimizes incremental trip cost; \emph{Regret-2 Insertion} prioritizes casualties with large regret differences $r_i = c_i^{(2)} - c_i^{(1)}$ between best and second-best insertions; \emph{Severity Priority Repair} enforces triage priority orderings ($\text{S1} \succ \text{S2} \succ \text{S3}$); \emph{Emergency Direct Repair} assigns critical S1 casualties to the earliest available vehicle; \emph{Bed-Aware Capacity Repair} checks downstream bay availability to avoid queue overflow; and \emph{Hospital Direct Repair} ensures mandatory Regional Hospital routing for $h_i = 1$ casualties.

\begin{figure*}[pos=t]
\centering
\includegraphics[width=\textwidth]{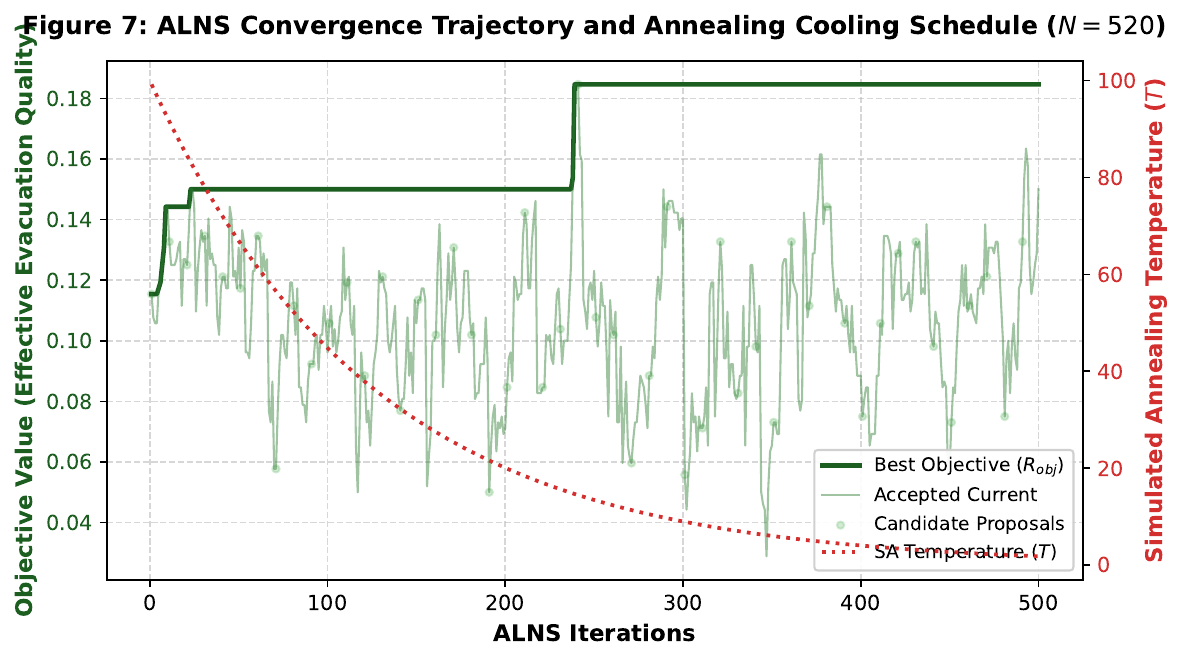}
\caption{ALNS convergence trajectory and Simulated Annealing cooling schedule across 500 iterations, demonstrating objective improvement from 0.12 to 0.18 (+60.00\%).}
\label{fig:alns_convergence}
\end{figure*}

\begin{figure*}[pos=t]
\centering
\includegraphics[width=\textwidth]{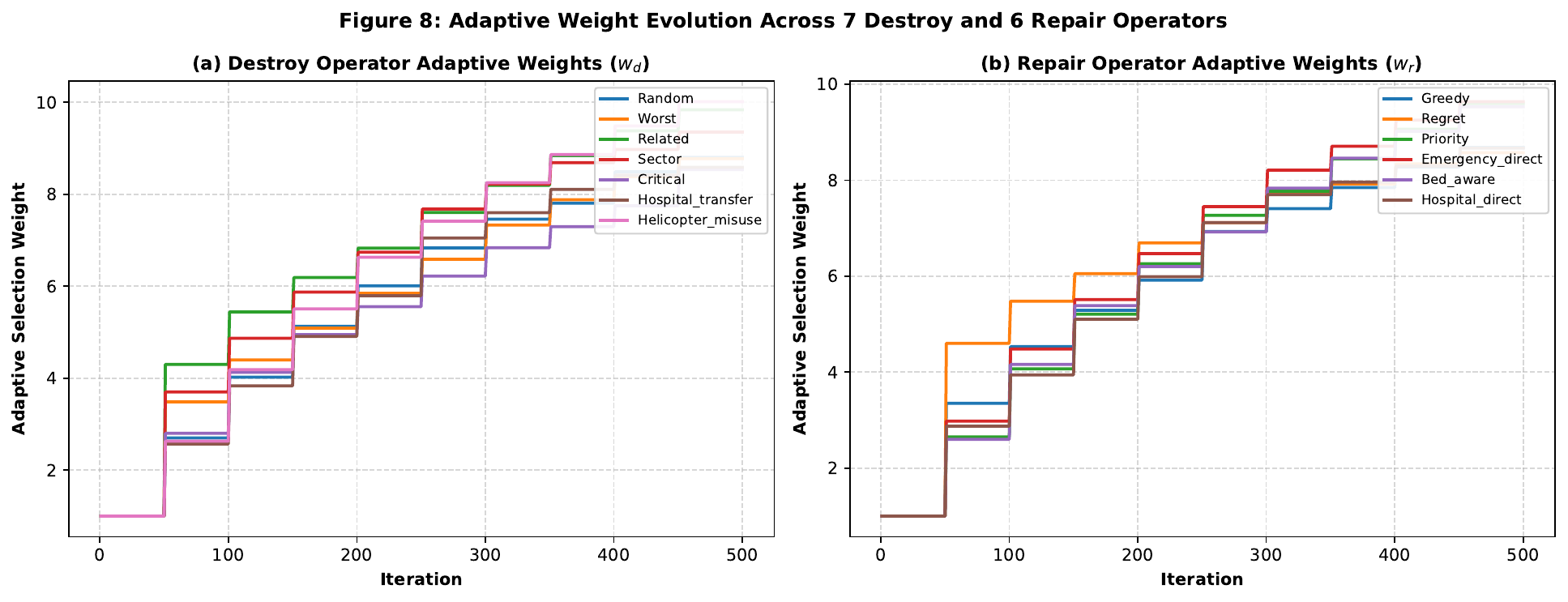}
\caption{Evolution of adaptive operator selection weights ($w_d, w_r$) across ALNS segments, highlighting the emergence of high-performing operators (Helicopter Misuse Destroy and Emergency Direct Repair).}
\label{fig:alns_operators}
\end{figure*}

\subsection{Convergence Trajectory and Operator Dynamics}
\label{sec:appendix_alns_dynamics}
Optimization dynamics across 500 iterations are shown in Fig.~\ref{fig:alns_convergence} and Fig.~\ref{fig:alns_operators}. As depicted in Fig.~\ref{fig:alns_convergence}, simulated annealing acceptance facilitates escape from local optics, yielding a 60.00\% improvement in objective score (0.12 to 0.18) with steady convergence.

Tracking the evolution of adaptive operator selection weights in Fig.~\ref{fig:alns_operators} illustrates the relative contribution of individual operators:
\begin{itemize}
    \item Among destroy operators, \emph{Helicopter Misuse Destroy} ($w = 10.012$) and \emph{Related Shaw Destroy} ($w = 9.837$) attain the highest selection weights, indicating that reallocating aerial assets and restructuring spatial clusters are the most effective neighborhood moves.
    \item Among repair operators, \emph{Emergency Direct Repair} ($w = 9.634$) and \emph{Severity Priority Repair} ($w = 9.597$) achieve higher weights than greedy cost insertion ($w = 8.684$). By prioritizing high-urgency casualties and avoiding batching delays, these operators instantiate the arrival-flow smoothing mechanism that reduces downstream facility queueing.
\end{itemize}


\bibliographystyle{cas-model2-names}

\bibliography{refs}

\end{document}